\documentclass[12pt]{article}
\usepackage{eucal}
\usepackage{latexsym, amssymb, amsmath, amsthm}
\usepackage{epsfig, xspace}
\usepackage[svgnames]{xcolor}
\usepackage{ifthen}
\usepackage[cmtip,all]{xy}
\usepackage[shortlabels]{enumitem}
\usepackage{tikz}
\usetikzlibrary{arrows.meta, shapes}

\setlist{topsep=.5ex, itemsep=.5ex, parsep=0ex, partopsep=0ex}

\newcommand{\stable}{\mathfrak{S}}
\newcommand{\CC}{\mathbb{C}}
\newcommand{\NN}{\mathbb{N}}

\newcommand{\RR}{\mathbb{R}}

\newcommand{\PP}{\mathbb{P}}

\newcommand{\calF}{\mathcal{F}}
\newcommand{\calR}{\mathcal{R}}

\newcommand{\head}{\text{\sc head}}
\newcommand{\tail}{\text{\sc tail}}
\newcommand{\rv}{\text{\sc r}_1}
\newcommand{\re}{\text{\sc r}_+}
\newcommand{\drt}{\text{\sc t}_2}
\newcommand{\vrt}{\text{\sc t}_1}
\newcommand{\ert}{\text{\sc t}_+}
\newcommand{\urt}{\text{\sc t}_0}

\newcommand{\wt}{\mathrm{wt}}

\newcommand{\sym}{\mathrm{sym}}
\newcommand{\sgn}{{\mathrm{sgn}}}

\newcommand{\boldw}{{\bf w}}
\newcommand{\boldx}{{\bf x}}
\newcommand{\boldy}{{\bf y}}
\newcommand{\boldz}{{\bf z}}

\newcommand{\MA}{{\mathrm{MA}}}
\newcommand{\hm}[2]{\mathop{{\textstyle \mathrm{hm}_{#1}^{#2}}}}
\newcommand{\Branden}{Br\"and\'en\xspace}

\newcommand{\defn}[1]{\textbf{\textit{#1}}}
\newtheorem{lemma}{Lemma}[section]
\newtheorem{theorem}[lemma]{Theorem}
\newtheorem{conjecture}[lemma]{Conjecture}
\newtheorem{example}[lemma]{Example}

\newtheorem{definition}[lemma]{Definition}
\newtheorem{remark}[lemma]{Remark}

\newtheorem{proposition}[lemma]{Proposition}
\newtheorem{corollary}[lemma]{Corollary}

\numberwithin{equation}{section}
\numberwithin{figure}{section}
\numberwithin{table}{section}

\tikzset{vertex/.style = {shape=circle,draw, inner sep=.4ex}}
\tikzset{rootvertex/.style = {shape=circle,draw, fill={Black}, inner sep=.4ex}}
\tikzset{headtail/.style = {shape=regular polygon, regular polygon sides=4,draw, fill={LightGrey}, inner sep=.4ex}}
\tikzset{edgerootvertex/.style = {shape=circle,draw, fill={White}, inner sep=.4ex}}
\tikzset{edgeroot/.style = {line width = 1ex, Grey}}
\tikzset{arrow/.style = -{Latex[length=1.2ex]}}
\tikzset{permarrow/.style = {dashed, arrow, Red}}

\title{Negative correlation for spanning forests}

\author{Kevin Purbhoo}

\begin{document}

\maketitle

\begin{abstract}
We propose a potential
strategy for proving a conjecture arising in work of
Grimmett and Winlker, Kahn, Pemantle, and Semple and Welsh,
which states that the uniform spanning forest
of any graph $G$ is edge-negatively-associated.  Concretely, this 
means that for any two edges $e, f \in G$, if a spanning forest $K$ 
of $G$ is chosen uniformly at random,
then the events $e \in K$ and $f \in K$ are negatively correlated.  
Our main result reduces the conjecture to an existence statement 
about stable polynomials, which does not involve 
the graph $G$.
We use this to prove the conjecture in the case where the
edges $e$ and $f$ are adjacent in $G$.
In the case where the edges are non-adjacent, we improve upon 
an approximation to the conjecture, due to \Branden and Huh.
\end{abstract}

\section{Introduction}
For a graph $G$, which may have loops or parallel edges,
let $\calF_0(G)$ denote the set of all (unrooted) spanning 
forests of $G$.  We study the forest generating function
\[
   F_0(G; \boldy) := \sum_{K \in \calF_0(G)} \prod_{e \in E(K)} y_e
\,.
\]
Here $\boldy = \{y_e \mid e \in E(G)\}$ is a set of independent 
variables, indexed by the edges of $G$.  
Specifically, we are interested in the following conjecture,
which has been proposed by
Grimmett and Winkler \cite{GW}, Kahn \cite{Kahn}, Pemantle \cite{Pemantle}
and Semple and Welsh \cite{SW}.

\begin{conjecture}
\label{conj:forest}
Let $e, f \in E(G)$ be distinct edges, and consider the polynomial
\[
\Delta_{ef} F_0(G; \boldy) := 
\partial_{y_e} F_0(G; \boldy) \cdot
\partial_{y_f} F_0(G; \boldy)
- 
F_0(G; \boldy) 
\cdot
\partial_{y_e} \partial_{y_f} F_0(G; \boldy) \,.
\]
We have
\[
  \Delta_{ef} F_0(G; \boldy) \geq 0
\quad\text{for all}\quad \boldy \geq 0
\,.
\]
That is, when the polynomial $\Delta_{ef} F_0(G; \boldy)$ is evaluated at any 
non-negative real values, the result is always 
a non-negative real number.  
\end{conjecture}

The polynomial $\Delta_{ef} F_0(G; \boldy)$ is called the 
\emph{Rayleigh difference} of $F_0(G; \boldy)$ in the variables
$y_e$ and $y_f$.

Conjecture~\ref{conj:forest} has the
following probabilistic interpretation.
Fix any two distinct edges $e, f \in E(G)$, and
suppose we choose a spanning forest $K$ uniformly at random from the
set $\calF_0(G)$.  If
\begin{equation}
\label{eq:prob}
    \PP\big[e \in K\big] \cdot \PP\big[f \in K\big]
   \,\geq \,\PP\big[e \in K\text{ and }f \in K\big]
\,,
\end{equation}
then the events $e \in K$ and $f \in K$
are said to be \emph{negatively correlated}.  
If negative correlation
holds for all pairs of edges $e,f \in E(G)$, we say that the 
uniform spanning forest of $G$ is \emph{edge-negatively-associated}.
Conjecture~\ref{conj:forest} implies that
the uniform spanning forest of $G$ is edge-negatively-associated.
More precisely, \eqref{eq:prob} is the inequality we obtain by taking
all $\boldy$-variables equal to $1$, and other choices of $\boldy$
give a similar statement for other probability distributions
on $\calF_0(G)$.


The corresponding statement for spanning trees was proved by 
Feder and Mihail \cite{FM}.  In this case, the Rayleigh difference
is a perfect square, a fact which 
appears in an older paper of Tutte \cite{Tutte}.
In their development of the theory of Lorentzian polynomials,
\Branden and Huh 
\cite{BH} established the negative correlation
inequality for spanning forests up to a factor of $2$, i.e.
\begin{equation}
\label{eq:bhbound}
2 \cdot \PP[e \in K] \cdot \PP[f \in K]
   \geq \PP[ e \in K\text{ and }f \in K]
\,.
\end{equation}
There have been also some recent developments on \eqref{eq:prob} in
the case where $G$ is a complete graph, see \cite{TZ}.  We note, 
however, that while a proof 
Conjecture \ref{conj:forest} for complete graphs would be sufficient to 
prove it for all $G$, the same is not true of \eqref{eq:prob}.

In this paper we devise a potential strategy
for proving Conjecture~\ref{conj:forest} for all $G$.
The strategy is based on a generalization of Kirchoff's matrix-tree theorem, 
two related identities involving generating functions for spanning forests,
and the theory of stable polynomials.
The key ideas are developed in Sections~\ref{sec:graphs}--\ref{sec:stable}.
The strategy is explained in Section~\ref{sec:strategy} and 
summarized in the statement of Lemma~\ref{lem:strategy},
which reduces the conjecture to finding a matrix and
a linear map satisfying certain conditions.  Furthermore, the 
conditions themselves are completely independent of the graph $G$.  
They depend only on the subgraph of $G$ defined by the two edges $e$ and $f$.  
Hence there are 
only two non-trivial cases to consider: the edges $e$ and $f$ are adjacent, 
or they are non-adjacent.
In Section~\ref{sec:adjacent}, we implement the strategy in the former 
case.  Thus we prove:

\begin{theorem}
\label{thm:adjacent}
For every graph $G$, Conjecture~\ref{conj:forest} is true in the case where
the edges $e,f \in E(G)$ are incident with a common vertex.
\end{theorem}

The case of non-adjacent edges is harder, and we have not yet found a 
matrix and linear
map which exactly satisfy our conditions.  It may be that none exists.
However, we have obtained a coarse approximate solution which yields an
improvement on the factor of $2$ in \eqref{eq:bhbound}.  

\begin{theorem}
\label{thm:nonadjacent}
For every graph $G$ and any pair of edges $e,f \in E(G)$, we have
\[
\Theta
\cdot
\partial_{y_e} F_0(G;\boldy)
\partial_{y_f} F_0(G; \boldy)
\geq 
F_0(G; \boldy) 
\partial_{y_e} \partial_{y_f} F_0(G; \boldy) 
\quad\text{for all}\quad \boldy \geq 0
\,,
\]
for $\Theta \approx 1.6952$.
\end{theorem}
Hence, for a spanning forest $K$ chosen uniformly at random from $\calF_0(G)$, 
we have 
\[
\Theta \cdot \PP[e \in K] \cdot \PP[f \in K]
\geq \PP[ e \in K\text{ and }f \in K]
\]
for the same value of $\Theta$.
We discuss this further in Section~\ref{sec:nonadjacent}.

\subsection*{Acknowledgements}
This paper has been a long time in the making.
I was introduced to Conjecture~\ref{conj:forest} in 2009 by
David Wagner.  He proposed a different approach to attacking the problem, 
which unfortunately, ultimately did not work.  The technique was initially
promising, but broke down
on graphs with $9$ vertices.  We decided that the negative results we could
prove were too esoteric to be publishable.  I am nevertheless
indebted to David for sharing his preliminary notes and ideas.  
I gained a lot of intuition from the failed attempts to solve the problem 
using his approach; this paper would not exist without them.
The approach here is substantially different, 
but some of David's ideas are still present in of the proof 
of Theorem~\ref{thm:gf}, and there are many other ideas 
in this paper that I learned from David, separately, over the years.
I also thank Gabriel Gauthier-Shalom,
who also worked on the earlier incarnation of the project for a time.
More recently, I thank Petter \Branden for an inspiring
conversation and a colloquium talk on Lorentzian polynomials.

Programming related to this project was carried out using Maple, SageMath,
and SciPy.
No generative AI tools were used to carry out this 
research in any of the
following ways: experimentation, exploration of examples, generating 
mathematical ideas, 
proving theorems, verifying results, answering mathematical questions,
generating code, or writing any part of the text of this paper.
I acknowledge that some search-engine-based AI
tools were used for technical support; examples include assistance with
installation of software, and copy-and-pasting error messages into
search engines to obtain more detailed explanations.
This research was partially
supported by NSERC grants RGPIN-355462 and RGPIN-04741-2018.

\section{Various types of trees and forests}
\label{sec:graphs}

Throughout, a \defn{graph} $G$ is defined to be a triple 
$(V(G), E(G), \rightarrow_G)$, 
where $V(G)$ is an arbitrary finite set of vertices, 
$E(G)$ is an arbitrary finite set
of edges, and $\rightarrow_G$ is the incidence relation on 
$E(G) \times V(G)$.  The notation $e \rightarrow_G a$ means that
the edge $e \in E(G)$ is incident with the vertex $a \in V(G)$.
Each edge is incident with
one or two vertices, and we write $e \rightarrow_G ab$ to mean $e \in E(G)$
is incident with both $a, b \in V(G)$.  Edges incident with only one vertex
are called \defn{loops}, and we write $e \rightarrow_G aa$ to mean that $e$
is a loop incident with $a$.  If we have distinct edges $e,f \in E(G)$,
such that $e \rightarrow_G ab$, $f \rightarrow_G ab$ we say that
$e$ and $f$ are \defn{parallel edges}.   
Any loop or pair of parallel edges
is considered to be a cycle in $G$.

Let $\pi = \{S_1, S_2, \dots, S_k\}$ be a set of pairwise disjoint subsets of 
$V(G)$.  We define the \defn{quotient graph} $G/\pi$ as follows.
Let $a_1, \dots, a_l$ be the elements of 
$V(G) \setminus (S_1 \cup \dots \cup S_k)$, and extend $\pi$ to a set 
partition $\hat \pi$ of $V(G)$ by adding these vertices as 
singleton blocks: 
\[
  \hat \pi := \{S_1, \dots, S_k, \{a_1\}, \dots, \{a_l\}\}
\,.
\]
Then $G/\pi$ is the graph 
with $V(G/\pi) = \hat \pi$, $E(G/\pi) = E(G)$, and
for $\alpha \in \hat \pi$, $e \rightarrow_{G/\pi} \alpha$ if and only if
$e \rightarrow_G a$ for some  $a \in \alpha$.

A \defn{subgraph} 
$H$ of $G$ is a graph such that $V(H) \subseteq V(G)$,
$E(H) \subseteq E(G)$ and $\rightarrow_H$ is the restriction
of the incidence relation $\rightarrow_G$ to $E(H) \times V(H)$.
$H$ is a \defn{spanning subgraph}
if $V(H) = V(G)$.  Every spanning subgraph
defines an equivalence relation on the vertices of $G$:
we write $a \sim_H b$ if vertices $a$ and $b$ are
in the same component of $H$, and $a \not \sim_H b$ otherwise.  
For $\pi = \{S_1, \dots, S_k\}$ as above, we say that $H$ has \defn{type} 
$\pi$ if the following two conditions hold: 
(1) if $a,b \in S_i$ then $a \sim_H b$,
(2) if $a \in S_i$, $b \in S_j$, $i \neq j$, then $a \not \sim_H b$.
Note that there is no condition on the vertices in 
$V(G) \setminus (S_1 \cup \dots \cup S_k)$.

In many situations, it is natural to consider graphs endowed with some 
additional discrete data; an example of this is a vertex-rooted graph, 
where in addition to the graph structure, one of the vertices is 
distinguished.
We will consider four varieties of trees. These will be notationally
associated with the symbols $0$, $1$, $^+$, and $2$:
\begin{enumerate}
\item[($0$)] Unrooted trees.  An \defn{unrooted tree} is a connected 
graph with no cycles, and no additional data.

\item[($1$)]
Vertex-rooted trees. A \defn{vertex-rooted tree} is a tree $T$, together with a
distinguished vertex $\rv(T) \in V(T)$, called the \defn{root vertex}.

\item[($^+$)]
Edge-rooted trees. An \defn{edge-rooted tree} is a tree $T$, together with a
distinguished edge $\re(T) \in E(T)$, called the \defn{root edge}.  

\item[($2$)]
Doubly rooted trees. 
A \defn{doubly rooted tree} is a tree $T$, together with a distinguished
ordered pair of vertices
$(\tail(T), \head(T)) \in V(T)^2$, called the \defn{tail} and
the \defn{head} of $T$.
The tail and head are not required to be distinct from each other.
\end{enumerate}

\begin{definition} \rm
A \defn{decorated spanning forest} of $G$ is a pair $(K, \gamma)$,
which are as follows.  $K$ is a spanning forest of $G$, and
each component of $K$ is endowed with additional discrete data to make 
it a tree of one of the four varieties above.
Different components of $K$ can be trees of different varieties: 
for example, one
component may be vertex-rooted, while another component is edge-rooted.
We write:
\begin{itemize}
\item $\urt(K)$ for the set components of $K$ that are unrooted trees;
\item $\vrt(K)$ for the set of components of $K$ that are vertex-rooted
trees, 
and 
\[
  \rv(K) = \{\rv(T) \mid T \in \vrt(K)\}
\]
for the set of all
root vertices;
\item $\ert(K)$ for the set of components of $K$ that are edge-rooted
trees,
and 
\[
  \re(K) = \{\re(T) \mid T \in \ert(K)\}
\]
for the set of all
root edges;
\item $\drt(K)$ for the set of components of $K$ 
which are doubly rooted trees,
and 
\begin{align*}
\head(K) &= \{\head(T) \mid T \in \drt(K)\}\, \\
\tail(K) &= \{\tail(T) \mid T \in \drt(K)\}
\end{align*}
for the sets of all heads and tails.
\end{itemize}
Thus, formally, $K = (K_0, \rv(K), \re(K), \head(K), \tail(K))$,
where $K_0$ is the underlying unrooted graph.
Finally, $\gamma : \drt(K) \to \drt(K)$ is a permutation 
of the set doubly rooted trees in $K$. 
Note that when none of the components
are of $K$ doubly rooted, then $\gamma$ is the empty map; in this
case we will simply write $K$ instead of $(K,\gamma)$.
\end{definition}

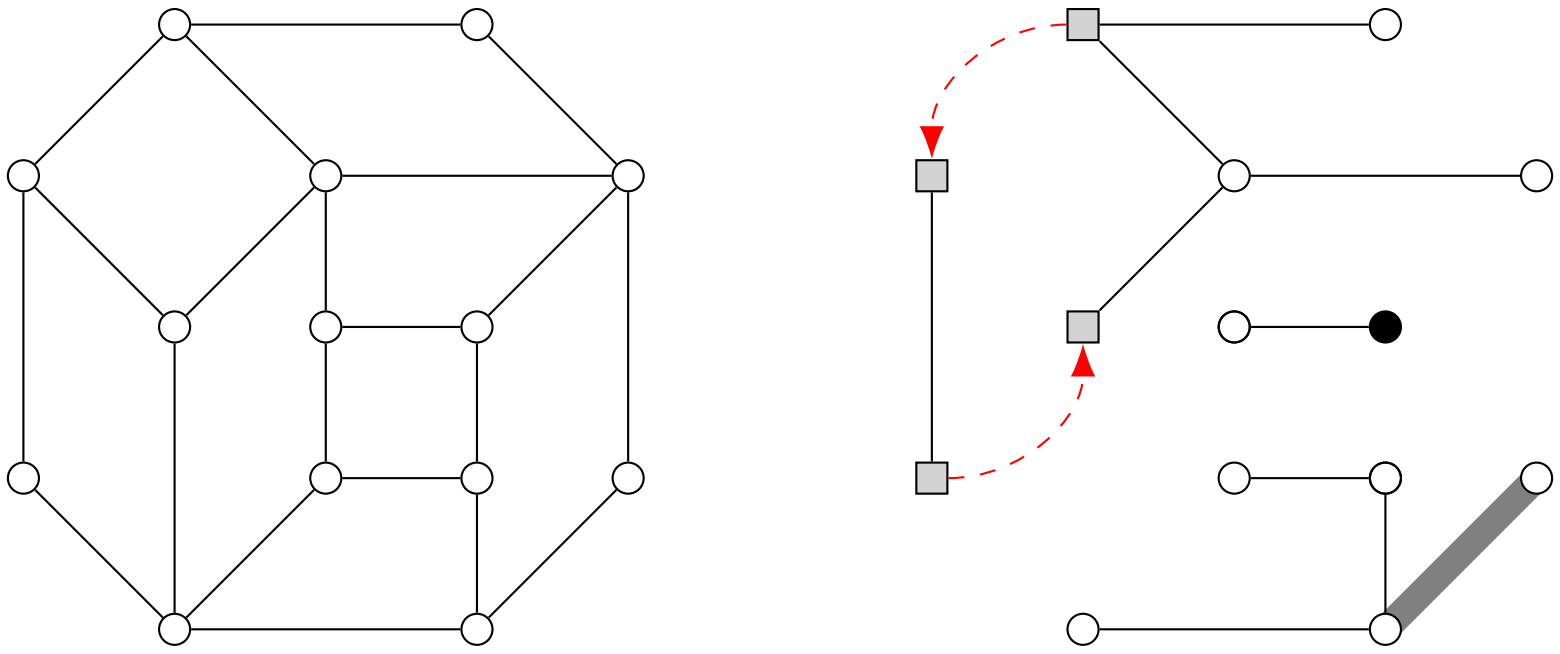
\begin{figure}
\begin{center}
\begin{tikzpicture}
\node[vertex] (a) at  (0,1) {};
\node[vertex] (b) at  (0,3) {};
\node[vertex] (c) at  (1,0) {};
\node[vertex] (d) at  (1,2) {};
\node[vertex] (e) at  (1,4) {};
\node[vertex] (f) at  (2,1) {};
\node[vertex] (g) at  (2,3) {};
\node[vertex] (h) at  (3,0) {};
\node[vertex] (i) at  (3,2) {};
\node[vertex] (j) at  (3,4) {};
\node[vertex] (k) at  (4,1) {};
\node[vertex] (l) at  (4,3) {};
\node[vertex] (m) at  (2,2) {};
\node[vertex] (n) at  (3,1) {};

\draw (a) -- (b);
\draw (a) -- (c);
\draw (b) -- (d);
\draw (b) -- (e);
\draw (c) -- (d);
\draw (c) -- (f);
\draw (c) -- (h);
\draw (d) -- (g);
\draw (e) -- (g);
\draw (e) -- (j);
\draw (f) -- (m);
\draw (m) -- (g);
\draw (f) -- (n);
\draw (m) -- (i);
\draw (g) -- (l);
\draw (h) -- (n);
\draw (n) -- (i);
\draw (h) -- (k);
\draw (i) -- (l);
\draw (j) -- (l);
\draw (k) -- (l);
\end{tikzpicture}
\qquad\qquad
\begin{tikzpicture}
\draw[edgeroot] (3,0) -- (4,1);

\node[headtail] (a) at  (0,1) {};
\node[headtail] (b) at  (0,3) {};
\node[vertex] (c) at  (1,0) {};
\node[headtail] (d) at  (1,2) {};
\node[headtail] (e) at  (1,4) {};
\node[vertex] (f) at  (2,1) {};
\node[vertex] (g) at  (2,3) {};
\node[edgerootvertex] (h) at  (3,0) {};
\node[rootvertex] (i) at  (3,2) {};
\node[vertex] (j) at  (3,4) {};
\node[edgerootvertex] (k) at  (4,1) {};
\node[vertex] (l) at  (4,3) {};
\node[vertex] (m) at  (2,2) {};
\node[vertex] (n) at  (3,1) {};

\draw (b) -- (a);
\draw (c) -- (h);
\draw (d) -- (g);
\draw (g) -- (e);
\draw (f) -- (n);
\draw (m) -- (i);
\draw (g) -- (l);
\draw (h) -- (n);
\draw (j) -- (e);
\node[vertex] (m) at  (2,2) {};
\node[vertex] (n) at  (3,1) {};
\draw[permarrow] (e) to [out=180, in=90] (b);
\draw[permarrow] (a) to [out=0, in=270] (d);
\end{tikzpicture}
\caption{A graph $G$ (left), and a decorated spanning forest 
$(K, \gamma) \in \calF_{1^+2}(G)$ (right).
$K$ has one vertex-rooted component, one edge-rooted component, 
and two doubly rooted components.  
Root vertices are shown in black; root edges are shown as thick lines; 
head and tail vertices are shown as squares.
The map $\gamma$ is represented by the dashed red arrows, which are drawn 
from the head of $T$ to the tail 
of $\gamma(T)$ for each component $T \in \drt(K)$.
As such, the direction of these arrows also distinguishes
heads from tails: the heads (resp. tails) are the square vertices with an 
outgoing (resp. incoming) arrow.
In this example, $\gamma$ interchanges the two doubly rooted 
components of $K$.}
\label{fig:decorated}
\end{center}
\end{figure}

We use notation of the form $\calF_{\text{X}}(G)$ to refer to the
set of decorated spanning forests of $G$
in which the types of trees allowed are indicated by the subscript X.  
For example, $\calF_{1^+2}(G)$ is the set of all decorated spanning
forests of $G$ in which every component is either vertex-rooted, 
edge-rooted, or
doubly rooted (and none of the components are unrooted).  
Figure~\ref{fig:decorated} shows an example of a graph $G$ and
a spanning forest in $\calF_{1^+2}(G)$.
On the other hand,
$\calF_{0}(G)$ can be regarded as the set of all spanning 
forests of $G$ in the traditional sense 
(all of the trees are unrooted, and since there are no
doubly rooted trees, the permutation $\gamma$ is irrelevant).  
We will specifically be considering the following combinations:
$\calF_{0}(G)$, $\calF_1(G)$, $\calF_{1^+}(G)$, $\calF_2(G)$, 
$\calF_{02}(G)$, 
$\calF_{12}(G)$, and $\calF_{1^+2}(G)$.


\section{Forest generating functions}

Let $G = (V(G),E(G), \rightarrow_G)$ 
be a graph.
Let $\boldx = \{x_s \mid s \in V(G) \sqcup E(G) \}$ and
$\boldy = \{y_e \mid e \in E(G)\}$ be sets of variables.
Thus we have a $\boldx$-variable for each vertex and each edge,
and a $\boldy$-variable for each edge.
Put $y_a := 0$ for $a \in V(G)$, so that when we evaluate
a function at $\boldx = \boldy$, we are setting $x_e = y_e$
for $e \in E(G)$, and $x_a = 0$ for $a \in V(G)$.

Let $R$ be a commutative $\CC$-algebra, and let
$A$ be a square matrix with rows and columns indexed by $V(G)$ and
entries in $R$.
For now, we can think of the entries of $A$ as formal indeterminates,
and assume $R = \CC[A]$, the $\CC$-algebra generated by these 
indeterminates.
Later, however, we will impose constraints on the matrix $A$, 
and the entries will become polynomials involving a new set of variables.

We define generating functions for the sets
$\calF_{0}(G)$, $\calF_1(G)$, etc., by assigning to 
each edge, to each possible root vertex or root edge, 
and to each possible permutation $\gamma$ an
``elementary weight'', 
which is an element of the ring $R[\boldx,\boldy]$.
These elementary weights depend on which of the 
sets $\calF_{\text{X}}(G)$ we are considering, and they 
are described below.
The generating function 
is then 
defined to be 
\[
F_\text{X}(G; -) :=
\sum_{(K, \gamma) \in \calF_\text{X}(G)} \wt(K, \gamma)
\,,
\]
where $\wt(K,\gamma) \in R[\boldx,\boldy]$ is the product of
all of the elementary weights associated with $(K, \gamma)$.  For example,
for $\calF_{12}(G)$, $\wt(K, \gamma)$ is the product of the weights
of all the edges of $K$, times the product of the weights of all the
root vertices, times the weight of $\gamma$.

\begin{itemize}
\item $F_0(G;\boldy)$ is the generating function for $\calF_0(G)$,
the ordinary spanning forests of $G$.
For $K \in \calF_0(G)$, each edge $e \in E(K)$ is assigned the elementary
weight $y_e$.

\item
$F_1(G;\boldx)$ and
$F_{1^+}(G; \boldx, \boldy)$ are the generating functions for 
$\calF_1(G)$ and $\calF_{1^+}(G)$, respectively.
For $K \in \calF_1(G)$ or 
$K \in \calF_{1^+}(G)$, 
each root vertex $a \in \rv(K)$ is assigned the elementary weight 
$1+x_a$, each root edge $e \in \re(K)$ is assigned the elementary weight $-y_e$.
Each non-root edge $e \in E(K) \setminus \re(K)$ 
is assigned the elementary weight $x_e$. 

\item $F_{2}(G;A; \boldx)$ is the generating function for
$\calF_2(G)$.
For $(K, \gamma) \in \calF_2(G)$, 
each edge $e \in E(K)$ is assigned the elementary weight $x_e$.
The permutation $\gamma$ is assigned the elementary weight
\[
         \wt_K(\gamma) := \sgn(\gamma) \prod_{T \in \drt(K)}
                 A_{\head(T),\tail(\gamma(T))}
\,.
\]

\item $F_{02}(G;A; \boldy)$, $F_{12}(G;A; \boldx)$, and
$F_{1^+2}(G;A; \boldx, \boldy)$ are the generating functions for
$\calF_{02}(G)$, $\calF_{12}(G)$, and $\calF_{1^+2}(G)$ respectively.
For $(K, \gamma)$, 
the elementary weights for edges and roots of $K$ are the same as for
$F_0(G;\boldy)$, $F_1(G; \boldx)$, and $F_{1^+}(G; \boldx, \boldy)$,
respectively.  The elementary weight for $\gamma$ is the same as for
$F_2(G; A; \boldx)$.
\end{itemize}

Note that the definition of
$F_0(G; \boldy)$ given above coincides with the definition given
in the introduction.

\begin{example} \rm
We illustrate the definition by computing 
$F_{1^+}(G; \boldx, \boldy)$ and $F_{02}(G; A; \boldy)$
for the complete graph on two vertices:
$V(G) = \{1,2\}$, $E(G) = \{e\}$, with $e \rightarrow_G 12$.
\begin{itemize}
\item
$\calF_{1^+}(G)$ consists of the following four decorated spanning forests.
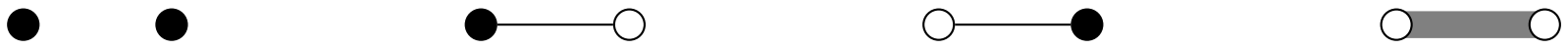
\begin{align*}
&
\begin{tikzpicture}
\node[rootvertex] (a) at  (0,0) {};
\node[rootvertex] (b) at  (1,0) {};
\end{tikzpicture}
&&
\begin{tikzpicture}
\node[rootvertex] (a) at  (0,0) {};
\node[vertex] (b) at  (1,0) {};
\draw (a) -- (b);
\end{tikzpicture}
&&
\begin{tikzpicture}
\node[vertex] (a) at  (0,0) {};
\node[rootvertex] (b) at  (1,0) {};
\draw (a) -- (b);
\end{tikzpicture}
&&
\begin{tikzpicture}
\draw[edgeroot] (0,0) -- (1,0);
\node[edgerootvertex] (a) at  (0,0) {};
\node[edgerootvertex] (b) at  (1,0) {};
\end{tikzpicture}
\end{align*}
Therefore,
\[
   F_{1^+}(G; \boldx, \boldy) = (1+x_1)(1+x_2) + (1+x_1)x_e + (1+x_2)x_e - y_e
\,.
\]

\item
$\calF_{02}(G)$ consists of the following ten decorated spanning forests.
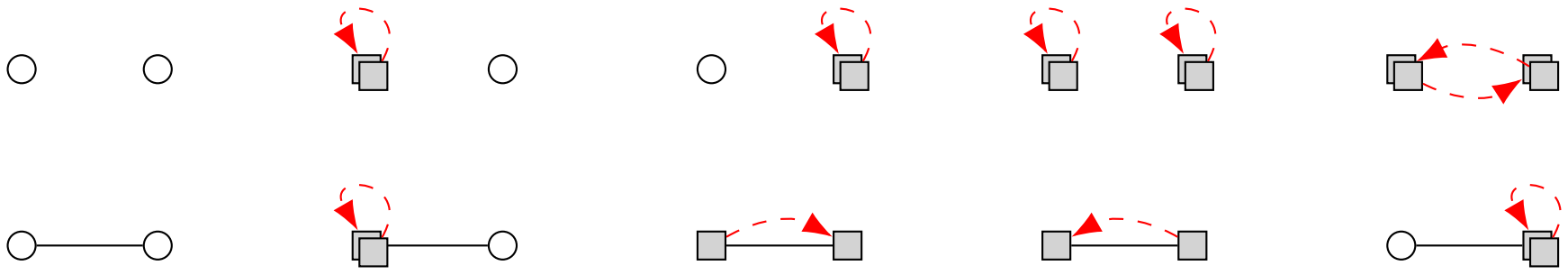
\begin{align*}
&\begin{tikzpicture}
\useasboundingbox (0,0) rectangle (1,0);
\node[vertex] (a) at  (0,0) {};
\node[vertex] (b) at  (1,0) {};
\end{tikzpicture}
&&
\begin{tikzpicture}
\useasboundingbox (0,0) rectangle (1,0);
\node[headtail] (a) at  (0,0) {};
\node[headtail] (aa) at  (0.05,-0.05) {};
\node[vertex] (b) at  (1,0) {};
\draw[permarrow] (aa) to [out=60,in=120, looseness=7] (a);
\end{tikzpicture}
&&
\begin{tikzpicture}
\useasboundingbox (0,0) rectangle (1,0);
\node[vertex] (a) at  (0,0) {};
\node[headtail] (b) at  (1,0) {};
\node[headtail] (bb) at  (1.05,-0.05) {};
\draw[permarrow] (bb) to [out=60,in=120, looseness=7] (b);
\end{tikzpicture}
&&
\begin{tikzpicture}
\useasboundingbox (0,0) rectangle (1,0);
\node[headtail] (a) at  (0,0) {};
\node[headtail] (b) at  (1,0) {};
\node[headtail] (aa) at  (0.05,-0.05) {};
\node[headtail] (bb) at  (1.05,-0.05) {};
\draw[permarrow] (aa) to [out=60,in=120, looseness=7] (a);
\draw[permarrow] (bb) to [out=60,in=120, looseness=7] (b);
\end{tikzpicture}
&&
\begin{tikzpicture}
\useasboundingbox (0,0) rectangle (1,0);
\node[headtail] (a) at  (0,0) {};
\node[headtail] (b) at  (1,0) {};
\node[headtail] (aa) at  (0.05,-0.05) {};
\node[headtail] (bb) at  (1.05,-0.05) {};
\draw[permarrow] (aa) to [bend right] (b);
\draw[permarrow] (bb) to [bend right] (a);
\end{tikzpicture}
\\
&
\begin{tikzpicture}
\useasboundingbox (0,0) rectangle (1,1);
\node[vertex] (a) at  (0,0) {};
\node[vertex] (b) at  (1,0) {};
\draw (a) -- (b);
\end{tikzpicture}
&&
\begin{tikzpicture}
\useasboundingbox (0,0) rectangle (1,1);
\node[headtail] (a) at  (0,0) {};
\node[vertex] (b) at  (1,0) {};
\draw (a) -- (b);
\node[headtail] (aa) at  (0.05,-0.05) {};
\draw[permarrow] (aa) to [out=60,in=120, looseness=7] (a);
\end{tikzpicture}
&&
\begin{tikzpicture}
\useasboundingbox (0,0) rectangle (1,1);
\node[headtail] (a) at  (0,0) {};
\node[headtail] (b) at  (1,0) {};
\draw (b) to (a);
\draw[permarrow] (a) to [bend left] (b);
\end{tikzpicture}
&&
\begin{tikzpicture}
\useasboundingbox (0,0) rectangle (1,1);
\node[headtail] (a) at  (0,0) {};
\node[headtail] (b) at  (1,0) {};
\draw (a) to (b);
\draw[permarrow] (b) to [bend right] (a);
\end{tikzpicture}
&&
\begin{tikzpicture}
\useasboundingbox (0,0) rectangle (1,1);
\node[vertex] (a) at  (0,0) {};
\node[headtail] (b) at  (1,0) {};
\node[headtail] (bb) at  (1.05,-0.05) {};
\draw (a) -- (b);
\draw[permarrow] (bb) to [out=60,in=120, looseness=7] (b);
\end{tikzpicture}
\end{align*}
Here, a double square indicates a vertex which is both the head and tail of a
doubly rooted component.
Therefore,
\begin{align*}
   F_{02}(G; A; \boldy) = 
     1 &+ A_{11} + A_{22} + A_{11}A_{22}  - A_{12}A_{21} \\
     &+ y_e + A_{11}y_e +  A_{12}y_e + A_{21}y_e  + A_{22}y_e 
\,.
\end{align*}
\end{itemize}
\end{example}

Each of these generating functions is a \defn{multiaffine} polynomial;
that is, the polynomial has degree at most $1$ in each individual variable.
We now give formulas for these generating functions, and
describe the algebraic relationships between them.  The formulas
are variations on the matrix-tree theorem.

Consider the following square matrices, 
with rows and columns indexed by $V(G)$.  
Let $L(G; \boldx)$ 
be the weighted Laplacian matrix for $G$, with
respect the $\boldx$-edge variables:
the off-diagonal entries are
\begin{align*}
L(G;\boldx)_{ab} &= - \sum_{e \rightarrow_G ab} x_e
\qquad\text{for $a, b \in V(G)$, $a \neq b$,}
\intertext{and the diagonal entries are}
L(G;\boldx)_{aa} &= 
+ \sum_{\substack{e \rightarrow_G a \\ e \not \rightarrow_G aa}} x_e
\qquad\text{for $a \in V(G)$.}
\end{align*}
Let $D(G; \boldx)$
be the diagonal matrix with diagonal entries given by the corresponding
$\boldx$-vertex variables: $D(G; \boldx)_{aa} = x_a$.  
Let $I$ be the identity matrix.

For each edge $e \in E(G)$, we define an $R$-linear operator
$\Phi_e : R[\boldx, \boldy] \to R[\boldx, \boldy]$ as follows.
Let $u$ be another variable.
If $e \rightarrow_G ab$, let 
$\sigma_e : R[\boldx, \boldy] \to R[\boldx, \boldy, u]$ be
the $R$-algebra homomorphism defined by 
$\sigma_e(x_a) = x_a + u$ and $\sigma_e(x_b) = x_b + u$,
with all other variables mapping to themselves.  Then define
\[
  \Phi_e P(\boldx,\boldy) := \sum_{n \geq 0} 
   (-y_e)^{n}\,
   \big[u^{2n}\big] 
   \sigma_e P(\boldx,\boldy) \,.
\]
The operators $\Phi_e$, $e \in E(G)$, commute.
Let $\Phi_G := \prod_{e \in E(G)} \Phi_e$.

\begin{theorem} 
\label{thm:gf}
The generating functions above are given by the 
following formulas.
\begin{align}
\label{eq:F1}
F_1(G; \boldx) 
&= \det(I + L(G;\boldx) + D(G;\boldx))
\\
\label{eq:F1+}
F_{1^+}(G; \boldx, \boldy) 
&= \Phi_G \det(I + L(G;\boldx) + D(G;\boldx))
\\
\label{eq:F0}
F_{0}(G; \boldy) 
&= \Phi_G \det(I+ L(G;\boldx) + D(G;\boldx)) \Big|_{\boldx = \boldy}
\\[1ex]
\label{eq:F2}
F_{2}(G; A; \boldx) 
&= \det(A + L(G;\boldx))
\\
\label{eq:F12}
F_{12}(G; A; \boldx) 
&= \det(I+ A + L(G;\boldx) + D(G;\boldx))
\\
\label{eq:F1+2}
F_{1^+2}(G; A; \boldx, \boldy) 
&= 
\Phi_G \det(I+ A + L(G;\boldx) + D(G;\boldx))
\\
\label{eq:F02}
F_{02}(G; A; \boldy) &= 
\Phi_G \det(I+ A + L(G;\boldx) + D(G;\boldx)) \Big|_{\boldx = \boldy}
\end{align}
\end{theorem}
In particular, the seven generating functions are all closely related, as
summarized in the diagram below. 
%
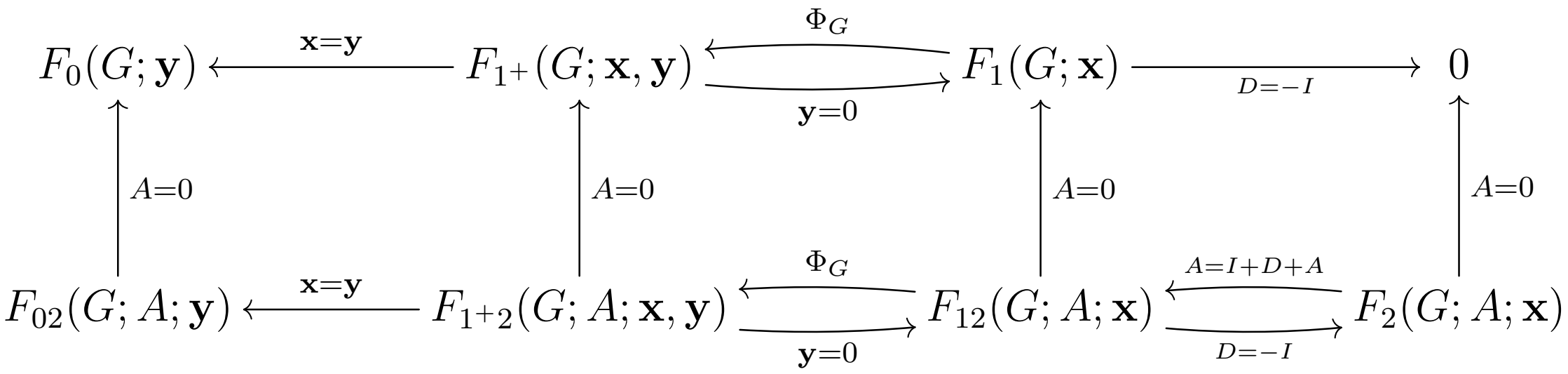
\[
\xymatrixcolsep{4em}
\xymatrixrowsep{4em}
\xymatrix{
F_0(G;\boldy) 
&  
F_{1^+}(G; \boldx, \boldy)
\ar@/_/[r]_-{\boldy=0}
\ar[l]_-{\boldx = \boldy} 
& 
F_1(G; \boldx) 
\ar@/_/[l]_-{\Phi_G} 
\ar[r]_-{\scriptscriptstyle D=-I}
&
_{\phantom{2}}{0}_{\phantom{2}}
\\
F_{02}(G; A;\boldy) 
\ar[u]_-{A = 0}
&  
F_{1^+2}(G;A;  \boldx, \boldy)
\ar@/_/[r]_-{\boldy=0}
\ar[l]_-{\boldx = \boldy} 
\ar[u]_-{A = 0}
& 
F_{12}(G;A; \boldx) 
\ar@/_/[r]_-{\scriptscriptstyle D=-I}
\ar@/_/[l]_-{\Phi_G} 
\ar[u]_-{A = 0}
& 
F_{2}(G;A; \boldx) 
\ar@/_/[l]_-{\scriptscriptstyle A = I{+}D{+}A}
\ar[u]_-{A = 0}
}
\]

\begin{proof}
We first argue that all of these formulas follow from \eqref{eq:F2}.
It is clear that \eqref{eq:F12}--\eqref{eq:F02} imply 
\eqref{eq:F1}--\eqref{eq:F0},
since when $A=0$ all $K$ that have a doubly rooted component contribute
a weight of $0$ to the generating function.  Furthermore \eqref{eq:F12}
implies \eqref{eq:F1+2}, since for $e \rightarrow_G ab$, 
the operator $\Phi_e$
creates terms corresponding to forests which are edge-rooted at $e$,
derived from forests which are vertex-rooted at both $a$ and $b$.
To see that \eqref{eq:F1+2} implies \eqref{eq:F02},
note that for each $K \in \calF_{1^+2}$,
when we set $\boldx = \boldy$, the weight of $K$ becomes 
$(-1)^{\#\ert(K)} \prod_{e \in E(K)} y_e$.
For each component of $K$, the number of vertices is one more than 
the number of edges.  Therefore, 
when we sum over all $K$ with the same underlying 
(unrooted) forest $K_0$, we get exactly $\prod_{e \in E(K_0)} y_e$.
Finally \eqref{eq:F2} implies \eqref{eq:F12}, since the performing
substitution $A_{aa} \mapsto 1+x_a + A_{aa}$ corresponds to allowing 
a doubly rooted
tree with both its head and tail at vertex $a$ to become a 
vertex-rooted tree with root vertex at $a$.

We now prove \eqref{eq:F2} using the all-minors matrix-tree theorem,
see \cite{Chaiken}.  Assume $V(G) = \{1, \dots, n\}$, and
write $L = L(G; \boldx)$.  We have the expansion
\[
   \det(A + L) = \sum_{\substack{I,J \subseteq V(G) \\ |I| = |J|}}
   \sgn(I)\sgn(J) \,
   A(I|J) \,L[I|J]
\,,
\]
where $A(I|J)$ denotes the minor of $A$ with rows $I$ and columns $J$,
and $L[I|J]$ denotes the minor of $L$ with the
complementary rows and columns.
The signs are given by $\sgn(I) := (-1)^{i_1 + \dots +i_k - k(k+1)/2}$
if $I = \{i_1, \dots, i_k\}$.

Let $\calF^*_2(G)$ denote the set of all 
all spanning forests of $K$, with the additional data that each component 
of $K$ is doubly rooted.  Hence, $\calF_2(G) = \{(K,\gamma) \mid K \in 
\calF^*_2(G),\, \gamma \text{ is a permutation of }\drt(K))\}$.
Given $K \in \calF^*_2(G)$, we have a correspondence between
bijections $\zeta : \head(K) \to \tail(K)$
and permutations $\gamma$ of $\drt(K)$: 
namely, if $\zeta(i) = j$ then the
corresponding $\gamma$ maps the component of $i$ to the component of $j$.

The all-minors matrix-tree theorem
states that
\[
   \sgn(I) \sgn(J)\, L[I|J] = 
   \sum_{\substack{K \in \calF^*_2(G) \\ \head(K) = I \\ \tail(K) = J}}
    \sgn(I,J,K) \prod_{e \in E(K)} x_e
\,,
\]
where the sign on the right-hand-side is defined as follows.
Let $\zeta_0 : I \to J$ be the unique order preserving bijection between
$I$ and $J$, and let $\gamma_0$ be the corresponding
permutation of $\drt(K)$.  Then $\sgn(I,J,K) := \sgn(\gamma_0)$.
Meanwhile,
\[
   A(I|J) = \sum_{\zeta : I \to J} 
      \sgn(\zeta) \prod_{i \in I} A_{i, \zeta(i)}
\,,
\]
where the sum is taken over all bijections $\zeta : I \to J$, and
$\sgn(\zeta)$ is defined to be the sign of the permutation
$\zeta \circ \zeta_0^{-1}$.

Now, for any $K \in \calF^*_2(G)$, under the correspondence bijections
$\zeta : \head(K) \to \tail(K)$ and permutations $\gamma$ of $\drt(K)$,
we have
\[
   \sgn(\gamma) = \sgn(\zeta) \sgn(I,J,K) 
\,.
\]
Thus,
\begin{align*}
   \sgn(I) \sgn(J) \,
   A(I|J) \,
   L[I|J] 
   &=
   \sum_{\substack{K \in \calF^*_2(G) \\ \head(K) = I \\ \tail(K) = J}}
   \sum_{\zeta : I \to J}
    \sgn(\zeta) \sgn(I,J,K) 
     \prod_{i \in I} A_{i, \zeta(i)}
     \prod_{e \in E(K)} x_e
\\
   &=
   \sum_{\substack{(K,\gamma) \in \calF_2(G) \\ \head(K) = I \\ \tail(K) = J}}
    \sgn(\gamma) \prod_{T \in \drt(K)} 
                 A_{\head(T),\tail(\gamma(T))}
    \prod_{e \in E(K)} x_e
\,.
\end{align*}
Summing over all $I,J$ gives \eqref{eq:F2}.
\end{proof}

%

\section{Decomposing forests along a subgraph}
Now fix a subgraph $H$ of $G$ and let $S = V(H)$.
Let $\overline H$ be the spanning subgraph of $G$ with 
$E(\overline H) = E(G) \setminus E(H)$.
For example, if we take $H$ to be a subgraph with no edges, 
then $\overline H = G$.
We now consider the relationship between spanning forests of
$G$, $H$, and $\overline H$.


Let $K$ be a spanning forest of $G$.  There is a unique set partition
$\pi$ of $S$ such that $K$ has type $\pi$:
for $a,b \in S$, $a$ and $b$ are in the same
block of $\pi$ if and only if $a \sim_K b$.  We call this set
partition the \defn{$S$-type} of $K$.  
For a given set partition $\pi$ of $S$, we write 
$\calF_\pi(G) \subset \calF_0(G)$ for the set of all 
spanning forests of $G$ that are of $S$-type $\pi$.
Let $F_\pi(G; \boldy)$ denote the generating function for $\calF_\pi(G)$.

If $K$ is a spanning forest of $G$,
then $K \cap \overline H$ is a spanning forest of $\overline H$, and
and $K \cap H$ is a spanning forest of $H$.  Furthermore, 
if $K \cap \overline H$ is of $S$-type $\pi$, then $(K \cap H)/\pi$
must be a spanning forest of $H/\pi$.  Conversely, every pair
$(K_0, K_1)$ where $K_0 \in \calF_\pi(\overline H)$ and 
$K_1 \in \calF_0(H/\pi)$ comes from a unique spanning forest $K$.
Hence we have a bijection
between the set of all spanning forest $\calF_0(G)$ and 
$\bigcup_\pi \calF_\pi(\overline H) \times \calF_0(H/\pi)$.

Consequently, we obtain a relationship between generating functions.



\begin{proposition}
\label{prop:partition-decomposition}
We have 
\begin{equation}
\label{eq:partition-decomposition}
   F_0(G; \boldy) = \sum_\pi F_0(H/\pi; \boldy) F_\pi(\overline H; \boldy)\,,
\end{equation}
where the sum is taken over all set partitions $\pi$ of $S$.
\qed
\end{proposition}



%
Now, let $A$ be a matrix with rows and columns indexed by $S$.  
If $\pi$ is a set partition of $S$ with
$k$ parts, define $A[\pi]$ to be the $k \times k$ 
square matrix with rows and columns indexed by $\pi$, where
\[
  A[\pi]_{\alpha \beta} = \sum_{a \in \alpha} \sum_{b \in \beta} A_{ab}
\]
for $\alpha, \beta \in \pi$.

We extend $A$ to a matrix with rows and columns
indexed by $V(G)$ by adding zeros.  In this way, we can consider the
generating function $F_{02}(\overline H; A; \boldy)$.

\begin{theorem}
\label{thm:matrix-forest}
We have
\begin{equation}
\label{eqn:matrix-forest}
   F_{02}(\overline H; A; \boldy)
   =
    \sum_\pi \det(I+A[\pi])\, F_\pi(\overline H; \boldy)
\end{equation}
where the sum is taken over all set partitions $\pi$ of $S$.
\end{theorem}

\begin{proof}
Fix $\pi$ and a spanning forest $K_0 \in \calF_\pi(\overline H)$.
Let 
\[ 
\calR(K_0) = \{(K, \gamma) \in \calF_{02}(\overline H) \mid E(K) = E(K_0)\}
\,.
\]
In other words, $\calR(K_0)$ is the set of all ways to extend $K_0$
to a decorated spanning forest in $\calF_{02}(\overline H)$, without
modifying the underlying set of edges.
We claim that
\[
\det(I+A[\pi]) 
= \sum_{(K,\gamma) \in \calR(K_0)}  \wt_K(\gamma)
\,.
\]
To see this, first recall that $\det(I+A[\pi])$ is the sum of all
principal minors of $A[\pi]$.
Next, note that 
$\wt_K(\gamma) = 0$
if $\head(T) \notin S$ or $\tail(T) \notin S$
for any component $T \in \drt(K)$, so in the right-hand-side sum
we need only consider $K$ for which all heads and tails are in $S$.
For such $K$, $\drt(K)$ corresponds to a subset of the blocks of $\pi$,
and $\gamma$ can be viewed as a permutation of these blocks.
To extend $K_0$ to $(K, \gamma)$ we must choose, for each
component $T$ which intersects $S$ non-trivially (i.e. each block of $\pi$), 
whether or not $T$ will become doubly rooted --- this corresponds to choosing
a principal minor of $A[\pi]$.
Then we must choose $\gamma$, which we regard as a permutation of the
chosen blocks of $\pi$ --- this corresponds to
choosing a product $\sgn(\gamma) \prod_\alpha A[\pi]_{\alpha, \gamma(\alpha)}$
in the Leibniz expansion of the chosen principal minor.
Finally, for those $T$ which are to become doubly rooted, we must choose 
vertices $\head(T), \tail(T) \in \alpha$,
where $\alpha = S \cap V(T)$ is the block of $\pi$ associated to $T$
--- this corresponds to choosing a term in the expansion of the 
product $\prod_\alpha A[\pi]_{\alpha, \gamma(\alpha)}$.
Each such sequence of choices specifies both an extension
$(K, \gamma) \in \calR(K_0)$ and a corresponding algebraic term in
the expansion of $\det(I+A[\pi])$, and the algebraic term is 
precisely $\wt_K(\gamma)$. This proves the claim.

Multiplying both sides by $\prod_{e \in E(K_0)} y_e$ we obtain
\[
  \det(I+A[\pi])  \cdot \prod_{e \in E(K_0)} y_e
 = \sum_{(K,\gamma) \in \calR(K_0)} 
    \wt(K,\gamma)
\,.
\]
Finally, summing over all
$K_0$ and all $\pi$, we see that
right hand side is of \eqref{eqn:matrix-forest} is the generating
function for $\calF_{02}(\overline H)$.
\end{proof}

\begin{remark} \rm
\label{rmk:altcomb}
We give a second combinatorial interpretation 
of Theorem~\ref{thm:matrix-forest}, in the case where 
$A$ is a symmetric matrix.
Specifically, we take $A = L(H; \boldx) + D(H; \boldx)$; since $H$
is arbitrary, this can be regarded as an arbitrary symmetric matrix.

Define a $\overline H$-rooted spanning forest of $G$ to be a spanning
forest $K$ of $G$ where each component $T$ of $K$ is ``rooted'' at a
component of $T \cap \overline H$.  That is, we delete all the edges 
of $H$ from $T$ and choose an entire component of the forest that 
remains to call the root of $T$.

For $A = L(H; \boldx) + D(H; \boldx)$, 
both sides of \eqref{eqn:matrix-forest}
are equal to the generating function 
for $\overline H$-rooted spanning forests of 
$G$, where each edge $e \in E(\overline H)$ is
assigned weight $y_e$, each $e \in E(H)$ is assigned weight $x_e$, 
and each root 
$R$ is assigned the weight $1+ \sum_{a \in V(R) \cap S} x_a$.
For the right-hand side, this can been seen directly, using \eqref{eq:F1}
to give the interpretation of $\det(I+A[\pi])$. 
For the left-hand side, 
it is helpful to temporarily rename $D(H; \boldx)$
to $D(H; \boldx')$, to distinguish the variables appearing here from the 
variables in $D(\overline H; \boldx)$.  
We can then use \eqref{eq:F02} to compute
the left-hand side.  Notice that
$\det(I+ A + L(\overline H; \boldx) + D(\overline H; \boldx)) =
\det(I + L(G; \boldx) + D(G; \boldx) + D(H; \boldx')) 
= F_1(G; \boldx+\boldx')$.  (Here $\boldx + \boldx'$ means we substitute
$x_a \mapsto x_a + x'_a$ for $a \in S$ into \eqref{eq:F1}.)
Applying the map $\Phi_{\overline H}$ gives us a generating function
for spanning forests of $G$ which can be rooted at a vertex or an
edge of $\overline H$ (but not at an edge of $H$).  
Finally, as in the proof of \eqref{eq:F02},
performing the substitution $x_e = y_e$ for $e \in E(\overline H)$
and $x_a = 0$ for $a \in V(\overline H)$
gives a signed sum which simplifies to the generating function 
described above.

This choice of $A$ also allows us to see the relationship between
Proposition~\ref{prop:partition-decomposition} and
Theorem~\ref{thm:matrix-forest}.
If we apply the linear transformation
\[
   P(\boldx, \boldy) \mapsto \Phi_H P(\boldx, \boldy) \Big|_{\boldx = \boldy}
\]
to both sides of \eqref{eqn:matrix-forest} we recover 
\eqref{eq:partition-decomposition}, since
this transformation maps
$\det(I+A[\pi]) \mapsto F_0(H/\pi, \boldy)$ and 
$F_{02}(\overline H; A; \boldy) \mapsto F_0(G; \boldy)$.
\end{remark}

The main idea in this paper is that we can
find a transformation like the one described 
in the last paragraph of Remark~\ref{rmk:altcomb}, 
for other choices of the matrix $A$.
Let $\boldz = (z_1, \dots, z_m)$ be a new set of variables, and
suppose $A = A(\boldz)$ is a matrix where the entries 
are polynomials in $z_1, \dots, z_m$.

\begin{corollary}
\label{cor:transformation}
Let $\Psi : \CC[\boldz] \to \CC[\boldy]$ be a 
$\CC$-linear map.  If for every partition $\pi$ of $S$
we have $\Psi \det (I+A[\pi]) = F_0(H/\pi; \boldy)$, then
\[
     F_0(G;\boldy) = 
      \Psi F_{02}(\overline H; A(\boldz); \boldy)
\,.
\tag*{\qed}
\]
\end{corollary}

%

\section{A family of stable polynomials}
\label{sec:stable}

Let $\mathcal{H} = \{w \in \CC \mid \mathrm{Im}(w) > 0\}$ denote
the upper half-plane in $\CC$. 
A non-zero polynomial $P(\boldz) \in \CC[\boldz]$ 
is \defn{stable}
if the evaluation of $P$ at every point in $\mathcal{H}^m$ is non-zero.
By convention, the zero polynomial is also
considered to be stable.  
We write 
$\stable[\boldz]$ for the set of all stable
polynomials in $\CC[\boldz]$.  
Similarly, 
$\stable^\MA[\boldz] := \stable[\boldz] \cap \CC^\MA[\boldz]$ is
the set of multiaffine stable polynomials,
$\stable_{\geq 0}[\boldz] := \stable[\boldz] \cap \RR_{\geq 0}[\boldz]$ 
is the set of stable polynomials with non-negative real coefficients,
and $\stable^\MA_{\geq 0}[\boldz] 
:= \stable^\MA[\boldz] \cap \stable_{\geq 0}[\boldz]$ is the set of
multiaffine stable polynomials with non-negative coefficients.
$\overline{\stable[\boldz]}$ denotes the set of holomorphic
functions of $z_1, \dots, z_m$ that are expressible as a limit of a 
sequence of stable polynomials, converging uniformly on compact subsets
of $\CC^m$.

Suppose $W \subseteq \CC[\boldz]$ is a subset of $\CC[\boldz]$, 
and $\Psi_W: W \to \CC[\boldz']$ is the restriction of a $\CC$-linear map
$\Psi : \CC[\boldz] \to \CC[\boldz']$.
We say that $\Psi_W$ is
a \defn{stability preserver}, if for all $P(\boldz) \in W \cap \stable[\boldz]$
we have $\Psi_W(P(\boldz)) \in \stable[\boldz']$.
(Note that in our definition, $W$ is not required to be a 
vector space, which is non-standard in the literature.)
Although it is not always straightforward to determine whether $\Psi_W$ is
a stability preserver, there are a number of theorems 
\cite{BB1, BB2, BBL, Branden, BH, COSW} which may be applicable.
We refer the reader to the survey article \cite{Wagner-survey} for 
further background on the theory of stable polynomials.

Now, suppose $A = A(\boldz)$ is of the form 
\begin{equation}
\label{eq:Aform}
A(\boldz) = \sum_{i=1}^m z_i B_i
\end{equation}
where $B_1, \dots, B_m$
are rank-one positive-semidefinite hermitian matrices.

\begin{lemma}
\label{lem:forest-stable}
If $\boldy \geq 0$ are regarded as non-negative constants, and
$A(\boldz)$ is of the form \eqref{eq:Aform}, then
$F_{02}(\overline H; A(\boldz); \boldy) \in 
\stable^\MA_{\geq 0}[\boldz]$. 
\end{lemma}

To prove this lemma, we use the following proposition.

\begin{proposition}
\label{prop:stability-preserver}
Suppose $y \geq 0$ is a non-negative real constant.
Let $\phi_y : \CC[\boldx, u] \to \CC[\boldx]$
be the linear map
\[
\phi_y P(\boldx, u) 
:= \frac{P(\boldx, i y^{1/2}) + P(\boldx, -i y^{1/2}) }{2}
=
\sum_{n \geq 0} (-y)^n\,\big[u^{2n}\big] P(\boldx, u) \,.
\]
Then $\phi_y$ is a stability preserver.
\end{proposition}

\begin{proof}
Let $\boldx' = \{x'_s \mid s \in V(G) \sqcup E(G) \}$ and $u'$ be
new variables, and let 
$\boldx \boldx' = \sum_{s \in V(G) \sqcup E(G)} x_s x'_s$.
By \cite[Theorem 1.3]{BB1},
it suffices to show that
$\phi_y \big(e^{-uu'} e^{-\boldx \boldx'} \big)
\in \overline{\stable[\boldx, \boldx, u']}$.
Since 
$\phi_y \big(e^{-uu'} e^{-\boldx \boldx'}\big) = 
\cos(y^{1/2} u')
e^{-\boldx \boldx'}$,
and $e^{-\boldx \boldx'}\
\in \overline{\stable[\boldx, \boldx']}$, we
just need to show that
$\cos(y^{1/2} u')
\in \overline{\stable[u']}$ for any $y \geq 0$.
But this follows from infinite product formula for cosine, which gives a 
sequence of stable polynomials that converges to the complex cosine function 
uniformly on compact sets.
\end{proof}

\begin{corollary}
\label{cor:forest-stable}
If $\boldy \geq 0$ are regarded as non-negative constants, 
then $\Phi_e : \CC[\boldx] \to \CC[\boldx]$ is a stability preserver,
for all $e \in E(G)$.
\end{corollary}

\begin{proof}
Recall that $\sigma_e : \CC[\boldx, \boldy] \to \CC[\boldx, \boldy, u]$ is
the homomorphism defined by 
$\sigma_e(x_a) = x_a + u$ and $\sigma_e(x_b) = x_b + u$,
if $e \rightarrow_G ab$,
with all other variables mapping to themselves.  This is a stability
preserver.  Hence,
$\Phi_e = \phi_{y_e} \circ \sigma_e$ is a composition of
two stability preservers.
\end{proof}

\begin{proof}[Proof of Lemma~\ref{lem:forest-stable}]
Since $I + A(\boldz) + L(\overline H; \boldx) 
+ D(\overline H; \boldx)$ is an affine
function of the variables, and the coefficient of each variable
is a rank-one positive-semidefinite matrix, 
$\det(I + A(\boldz) + L(\overline H; \boldx) + D(\overline H; \boldx))$ 
is stable
in $\CC[\boldx, \boldz]$ and multiaffine \cite[Proposition 2.4]{BB0}.
Since each $\Phi_e$ is a stability preserver when $\boldy \geq 0$,
$F_{02}(\overline H; A(\boldz); \boldx, \boldy)$ is stable.
Note, here we are using the fact that any stability preserver
that is not a rank-one map extends to a stability preserver in
any additional set of variables; hence 
Corollary \ref{cor:forest-stable} implies that
$\Phi_e : \CC[\boldx, \boldz]
\to \CC[\boldx, \boldz]$ is a stability preserver for $\boldy \geq 0$.
Since $\boldy$ are being regarded as real constants, 
evaluating at $\boldx = \boldy$ preserves 
stability, so $F_{02}(\overline H; A(\boldz); \boldy)$ is stable in $\boldz$.

These transformations are $\CC[\boldz]$-linear, and therefore 
preserve the fact that polynomial
is multiaffine in the $\boldz$-variables.  Note: it is
also multiaffine in the $\boldy$-variables, since we have
a combinatorial interpretation as a generating function for
$\calF_{02}(\overline H)$.

The fact that $F_{02}(\overline H; A(\boldz); \boldy)$ has non-negative
coefficients when $\boldy \geq 0$ follows from \eqref{eqn:matrix-forest}:
$F_\pi(\overline H; \boldy) \geq 0$, from its interpretation as 
a generating function,
and $\det(I+A[\pi])$ has non-negative coefficients since the matrices
$B_1, \dots, B_m$ are positive-semidefinite.
\end{proof}

\section{The general strategy}
\label{sec:strategy}

We now describe a potential strategy to prove Conjecture~\ref{conj:forest}.

Let $e,f \in E(G)$ be edges.
For a multiaffine polynomial $P(\boldy) \in \RR[\boldy]$,
the \defn{Rayleigh difference} for $e$ and $f$ is:
\[
\Delta_{ef} P(\boldy) = 
\partial_{y_e} P(\boldy)
\partial_{y_f} P(\boldy)
- 
P(\boldy) 
\partial_{y_e} \partial_{y_f} P(\boldy) \,.
\]
Our goal is to prove that $\Delta_{ef} F_0(G; \boldy) \geq 0$
when $\boldy \geq 0$.

We define a partial order on $\RR^\MA_{\geq 0}[y_e, y_f]$.
For $Q(y_e,y_f) = a y_ey_f + b y_e + cy_f +d$ and 
$Q'(y_e, y_f) = a' y_ey_f + b' y_e + c' y_f + d'$ with non-negative
real coefficients, write $Q \leq_{ef} Q'$ if $a \geq a'$, $b \leq b'$,
$c \leq c'$ and $d \geq d'$.  Thus $Q \leq_{ef} Q'$ implies 
$\Delta_{ef} Q(y_e,y_f) \leq \Delta_{ef} Q'(y_e,y_f)$.

Take $S = V(H)$ to be the set of vertices 
incident with either $e$ or $f$. Take $E(H) = \{e,f\}$.
Let $d = |S|$.
The strategy is to find a suitable matrix $A = A(\boldz)$
of the form \eqref{eq:Aform} and an $\RR$-linear map 
$\Psi: \RR[\boldz] \to \RR[y_e, y_f]$, 
with the following properties.

\begin{enumerate}
\item[(I)] For every set partition $\pi$ of $S$, 
$\Psi \det(I + A[\pi]) \leq_{ef} F_0(H/\pi; \boldy)$.

\item[(II)] 
$\Psi$ restricted to $\RR^\MA[\boldz] \cap \RR_{\geq 0}[\boldz]
\cap \RR[\boldz]_{\leq d}$ 
is a stability preserver.
Here $\RR[\boldz]_{\leq d}$ denotes the space of polynomials of 
degree at most $d$.
\end{enumerate}


\begin{lemma}
\label{lem:strategy}
If there exist a matrix $A(\boldz)$ of the form \eqref{eq:Aform}
and a map $\Psi$ satisfying (I) and (II), then
$\Delta_{ef} F_0(G; \boldy) \geq 0$ when $\boldy \geq 0$.
\end{lemma}

\begin{proof}
Throughout, we will regard the $\boldy$-variables other 
than $y_e$ and $y_f$ as non-negative constants.
The polynomial $F(\overline H; A(\boldz); \boldy)$ is then in 
$\CC^\MA[\boldz]$, since it does not involve the variables $y_e$ and $y_f$.
By Lemma~\ref{lem:forest-stable},
$F_{02}(\overline H; A(\boldz); \boldy)$ 
is stable in $\boldz$, and has non-negative real coefficients.
Thus property (II) implies that
$\Psi F_{02}(\overline H; A(\boldz); \boldy) \in \RR^\MA[y_e,y_f]$
is stable.

Using Proposition \ref{prop:partition-decomposition} and
Theorem \ref{thm:matrix-forest},
property (I) implies
\[
    \Psi F_{02}(\overline H; A(\boldz); \boldy) 
   \leq_{ef} F_0(G; \boldy) 
\,.
\]
Finally, a multiaffine polynomial 
$Q(y_e, y_f)$ in two variables is stable if and only if 
$\Delta_{ef} Q(y_e, y_f) \geq 0$.  Thus, 
$0 \leq \Delta_{ef} \Psi F_{02}(\overline H; A(\boldz); \boldy)
 \leq \Delta_{ef} F_0(G;\boldy)$.
\end{proof}

We now discuss two possible ways that one could establish condition (II).
First note that (II) is satisfied if $\Psi$ restricts to a stability 
preserver on the larger domain $\RR^\MA[\boldz]$.
There is a complete classification of
stability preservers when the domain is a space of multiaffine polynomials
\cite{BB1}, although in practice the criterion may be difficult to check.

Another possible way to achieve (II) is to use the theory of Lorentzian 
polynomials.
%
%
Lorentzian polynomials are closely related to stable polynomials;
however, unlike stable polynomials, it is straightforward to test
algorithmically if a polynomial is Lorentzian.
The definition we give here is equivalent to several other conditions,
which are described in \cite{BH}.
We will say that a monomial $M$ \defn{appears} in a polynomial $P$
if the coefficient of $M$ in $P$ is non-zero; we say that
a variable $z_i$ \defn{appears} in $P$ if $\partial_{z_i} P \neq 0$.
A homogeneous polynomial 
$P(\boldz) \in \RR[\boldz]$ has \defn{M-convex support} if 
the following condition holds: 
\begin{itemize}
\item
For every pair of monomials $M = z_1^{\eta_1} \dotsm z_m^{\eta_m}$,
$M' = z_1^{\eta'_1} \dotsm z_m^{\eta'_m}$ that appear in $P$, and
every index $i$ such that $\eta_i > \eta'_i$, there exists an index
$j$ such 
that $\eta_j < \eta'_j$ and the monomial $M z_i^{-1} z_j$ appears in $P$.
\end{itemize}
%

\begin{definition} \rm
\label{def:lor}
Let $P(\boldz) \in \RR[\boldz]$ be a homogeneous polynomial with
non-negative coefficients and M-convex support.
    $P$ is \defn{Lorentzian} if, additionally, one of the following 
    conditions holds:
    \begin{enumerate}[(a)]
    \item $\deg(P) = 2$ and
    the hessian matrix of $P$ has exactly one 
    positive eigenvalue;
    \item $\deg(P) = k>2$ and
     $\partial_{z_i} P(\boldz)$ is Lorentzian (of
    degree $k-1$) for every variable $z_i$ that appears in $P$;
    \item $P$ is the zero polynomial, or $\deg(P) < 2$.
    \end{enumerate}
    \end{definition}

    Now, let $z_0$ be an additional variable and write
    $\hat{\boldz} = (z_0, \dots, z_m)$.
For a monomial $z_1^{\eta_1}\dots z_m^{\eta_m} \in \CC[\boldz]$, let
$d_0 = \eta_1 + \dots + \eta_m$, and 
\[
   \hm{\boldz}{d} z_1^{\eta_1}\dots z_m^{\eta_m}  := \begin{cases}
       z_0^{d-d_0} z_1^{\eta_1}\dots z_m^{\eta_m} 
      & \quad \text{if $ d_0\leq d$} \\
       0 & \quad \text{if $d_0 > d$}\,.
   \end{cases}
\]
Extend $\hm{\boldz}{d}$ to a linear map $\CC[\boldz] \to \CC[\hat \boldz]$.
For a polynomial $P(\boldz) \in \CC[\boldz]$,
$\hm{\boldz}{d} P$ is the degree-$d$ \defn{homogenization} of $P$.

We have the following corollary of Lemma \ref{lem:forest-stable}.

\begin{corollary}
If $\boldy \geq 0$,
then $\hm{\boldz}{d} F_{02}(\overline H; A(\boldz); \boldy)
\in \hm{\boldz}{d} \RR^\MA[\boldz]$ is Lorentzian.
\end{corollary}

\begin{proof}
A theorem of Borcea, \Branden and Liggett \cite[Theorem 4.5]{BBL} asserts that 
if $P(\boldz)$ is a stable polynomial with non-negative real coefficients
and degree at most $d$,
then $\hm{\boldz}{d} P(\boldz)$ is stable.
A theorem of \Branden and Huh \cite[Proposition 2.2]{BH} states that 
homogeneous
stable polynomials with non-negative real coefficients are Lorentzian.
\end{proof}

Furthermore, for
$Q(y_e,y_f) \in \RR^\MA_{\geq 0}[y_e,y_f]$ we have the following
(cf. \cite[\S 2.1]{BH}):

\begin{proposition}
A polynomial
$Q(y_e,y_f) \in \RR^\MA_{\geq 0}[y_e,y_f]$ is stable if and only
if $\hm{y_e,y_f}{2} Q(y_e,y_f)$ is Lorentzian.
\qed
\end{proposition}

Thus, condition (II) is satisfied if there exists a linear map
\begin{equation}
\label{eq:lift}
\hat\Psi : \hm{\boldz}{d} \RR^\MA[\boldz] \to 
\hm{y_e,y_f}{2} \RR^\MA[y_e,y_f]
\end{equation}
satisfying the following conditions.
\begin{enumerate}
\item[(IIa)] 
For every $P \in \RR^\MA[\boldz]$ of degree at most $d$,
\[
   \hm{y_e,y_f}{2}\Psi(P) = \hat \Psi(\hm{\boldz}{d} P)
\,.
\]
\item[(IIb)] $\hat\Psi$ maps Lorentzian polynomials
to Lorentzian polynomials.
\end{enumerate}

\section{The case of adjacent edges}
\label{sec:adjacent}
We now implement the strategy devised in the previous section
to prove Theorem~\ref{thm:adjacent}.

\begin{proof}[Proof of Theorem~\ref{thm:adjacent}]
Without loss of generality, assume that
$V(G) = \{1, \dots, n\}$, and $e \rightarrow_G 12$, $f \rightarrow_G 13$.  
Take
\[
A(\boldz) = \begin{pmatrix}
z_1 & 0    &    0 \\
0 &  z_2 &  0 \\
0 &  0 & z_3
\end{pmatrix}
\,.
\]
Define $\Psi : \RR^\MA[\boldz] \to \RR^\MA[y_e, y_f]$
by
\[
    \Psi P(z_1, z_2, z_3) 
  = \partial_{z_1} P(z_1, y_e, y_f)
\,.
\]
$\Psi$ is a stability preserver, since differentiation preserves 
stability, so property (II) is satisfied.
Now we check property (I) directly.
\begin{center}
\begin{tabular}{c|c|c}
$\pi$ & $\det(I+A[\pi])$ & $\Psi \det(I+A[\pi])$ \\\hline
$\{1,2,3\}$ &
$(1+z_1)(1+z_2)(1+z_3)$ &
$1+ y_e + y_f  + y_e y_f$
\\
$\{12,3\}$ &
$(1+z_1+z_2)(1+z_3)$ &
$1+ y_f$
\\
$\{13,2\}$ &
$(1+z_1+z_3)(1+z_2)$ &
  $1+ y_e$
\\
$\{1,23\}$ & 
$(1+z_1)(1+z_2+z_3)$ &
  $1+ y_e + y_f$
\\
$\{123\}$  &
$1+z_1+z_2+z_3$ &
$1$
\end{tabular}
\end{center}
In each case, we have $\Psi \det(I + A[\pi]) = F_0(H/\pi; \boldy)$.
Thus by Lemma~\ref{lem:strategy}, we have
$\Delta_{ef} F_0(G; \boldy) \geq 0$ when $\boldy \geq 0$.
\end{proof}

\section{The case of non-adjacent edges}
\label{sec:nonadjacent}

In the case of non-adjacent edges, it unclear whether a matrix
$A(\boldz)$ and a linear map $\Psi$ satisfying the conditions of 
Lemma~\ref{lem:strategy} exist.  
This problem is significantly harder than in the case of adjacent 
edges --- for example, it not hard to show that $A(\boldz)$ cannot be diagonal 
in this case, and several other simple ideas can also be quickly ruled out.  

However, an approximate solution to (I) gives 
approximate results.  As such, even without an exact solution, we can
still improve upon the factor on the factor of $2$ in \eqref{eq:bhbound}.

Let
$\theta = (\theta_{ef}, \theta_e, \theta_f, \theta_\varnothing) \in \RR_+^4$,
with $\theta_{ef}, \theta_\varnothing \leq 1$, and $\theta_e, \theta_f \geq 1$.
For $Q(y_e,y_f) = a y_ey_f + b y_e + cy_f +d$, define
\[
\theta * Q 
:= a \theta_{ef} y_ey_f + b \theta_e y_e + c \theta_f y_f + d\theta_\varnothing
\,.
\]
We we will say that $A(\boldz)$ and $\Psi$ are a $\theta$-approximate
solution to (I) if the following condition holds:
\begin{enumerate}
\item[(I$'$)] For every set partition $\pi$ of $S$, 
$\Psi \det(I + A[\pi]) \leq_{ef} \theta * F_0(H/\pi; \boldy)$.
\end{enumerate}
Note that if $\theta = (1,1,1,1)$, condition (I$'$) becomes condition (I).
Using the same argument as in the proof of Lemma~\ref{lem:strategy}
we have the following:

\begin{lemma}
\label{lem:approximate}
Let $A(\boldz)$ be a matrix of the form \eqref{eq:Aform}
and let $\Psi$ be a map satisfying (II).
Let $\theta \in \RR_+^4$ be such that (I\,$'$) holds.  Then,
\[
\Big(\frac{\theta_e \theta_f}{\theta_{ef} \theta_\varnothing}\Big) 
\cdot
\partial_{y_e} F_0(G;\boldy)
\partial_{y_f} F_0(G; \boldy)
\geq 
F_0(G; \boldy) 
\partial_{y_e} \partial_{y_f} F_0(G; \boldy) 
\quad\text{for all}\quad \boldy \geq 0
\,.
\tag*{\qed}
\]
\end{lemma}

Thus, we can formulate the problem of improving 
upon \eqref{eq:bhbound}
as an optimization problem.  We want to find the best possible 
$\theta$-approximate solution to (I) subject to condition (II).
We now describe a way to carry this out, in
slightly more detail.

Without loss of generality, let
$V(G) = \{1, \dots, n\}$, and $e \rightarrow_G 12$, $f \rightarrow_G 34$.  
We will assume that two of our $\boldz$-variables are special
and associated with the edges $e$ and $f$:
write $\boldz = (z_e, z_f, z_1, \dots, z_m)$, and 
take $A(\boldz)$ to be of the form
\[
   A(\boldz) = z_e B_e + z_f B_f + \sum_{i=1}^m z_i B_i 
\,,
\]
where $B_i = v_i v_i^*$ for some unit vector $v_i \in \CC^4$, 
$i =1, \dots, m$, and 
\[
B_e = b_e 
\begin{pmatrix}
1 & -1 & 0 & 0 \\
-1 & 1 & 0 & 0 \\
0 & 0 & 0 & 0 \\
0 & 0 & 0 & 0 \\
\end{pmatrix}
\qquad
\text{and}\qquad
B_f = b_f
\begin{pmatrix}
0 & 0 & 0 & 0 \\
0 & 0 & 0 & 0 \\
0 & 0 & 1 & -1 \\
0 & 0 & -1 & 1 \\
\end{pmatrix}
\]
for some $b_e, b_f \in \RR_+$.

We search for a map $\hat \Psi$ as in \eqref{eq:lift}, with $d=4$,
satisfying (IIb).  Furthermore we want the the unique map
$\Psi$ defined by (IIa) to satisfy (I$'$) for some $\theta$.  
To this end, we will assume that $\hat \Psi$ maps the variables 
$z_e, z_f$ homomorphically to $y_e, y_f$.  That is, we assume that
there exists a linear map $\psi : \RR[z_0, z_1, \dots, z_m] \to \RR[y_0]$ 
such that
\begin{equation}
\label{eq:homomorphically}
  \hat \Psi(a z_e z_f + b z_e + c z_f + d)
  = \psi(a) y_e y_f + \psi(b) y_e + \psi(c) y_f + \psi(d)
\,,
\end{equation}
for all $a,b,c,d \in \RR[z_0, z_1, \dots, z_m]$ of degrees $2$, $3$, $3$
and $4$, respectively.
This structure ensures that the polynomials
$\Psi \det(I + A[\pi])$ and $F_0(H/\pi; \boldy)$ always 
have the same support
(i.e. a monomial appears in the former if and only if it appears
in the latter).  This implies that $\theta$ satisfying (I$'$) exists.

A sufficient condition for (IIb) to hold is if the symbol of
$\hat \Psi$ is Lorentzian \cite[Theorem 3.2]{BH}.
However, since we are assuming $\hat \Psi$ maps
$z_e, z_f$ homomorphically to $y_e, y_f$, this
is true if and only if the symbol of $\psi$ is Lorentzian.
The \defn{symbol} of $\psi$ is the polynomial
\[
    \sym_\psi(y_0, \boldw) = \sum_{(\eta_0, \dots, \eta_m) \in \NN^{m+1}} 
   \psi(z_0^{\eta_0} \dotsm z_m^{\eta_m}) 
    \prod_{i=0}^m {\lambda_i \choose \eta_i} w_i^{\lambda_i - \eta_i}
\in \RR[y_0, w_0, \dots, w_m]
\,.
\]
Here $\lambda_i$ is the maximum degree of $z_i$
that occurs among all the polynomials $\det(I+ A[\pi])$, i.e.
$\lambda_0 = 4$, and $\lambda_i = 1$ for $i =1, \dots, m$.
We impose the constraint that $\psi(M) > 0$ if a
monomial $M$ appears in
$[z_e^k z_f^l] \hm{\boldz}{4} \det(I+A[\pi])$ for some $\pi$ and
$k, l \in \{0,1\}$, and $\psi(M) = 0$ otherwise. 
This ensures that $\sym_\psi$ has M-convex support.
We ensure that $\sym_\psi$ is 
Lorentzian by imposing the constraint 
that the principal minors of the hessian matrices
in Definition~\ref{def:lor}(a) must have the correct signs:
specifically, a $k \times k$ principal minor should be zero or
have sign $(-1)^{k-1}$,
for $k \neq 0$.  This is equivalent to the hessian matrix having
a unique positive eigenvalue, see Remark~\ref{rmk:principalminors}.

In this way, for any fixed $m$, the conditions on $A(\boldz)$ and 
conditions (I$'$) and (II) are 
expressed as an explicit system of polynomial inequality constraints, and 
our objective is to minimize
$\frac{\theta_e \theta_f}{\theta_{ef} \theta_\varnothing}$
subject to these constraints.
Furthermore, this formulation gives us a simple way to verify that 
$\sym_\psi$ is 
Lorentzian using exact rational arithmetic, eliminating any concerns about 
finding false feasible solutions due to floating point arithmetic errors.
We emphasize that (II) must hold exactly, even if we are only looking
for approximate solutions to (I).

\begin{example} \rm
\label{ex:m2}
Using $m=2$, and the formulation described above, we obtained the 
following $b_e, b_f, v_1, v_2, \psi$:
{\scriptsize
\begin{gather*}
  b_e = b_f = 1
\\
v_1 = \begin{pmatrix}
 0.42017537174028 \\
  0.17393098715865804 -0.541453403897528i \\
  0.44055808659111634 -0.35965571074455716i \\
  -0.15346589455742315 -0.39118996299238407i 
\end{pmatrix}
\qquad
v_2 = \begin{pmatrix}
  -0.32541680894628067 \\
  0.2991140605436718 + 0.5518706503908687i \\
  0.5284102101287345 -0.3389724985862107i \\
  -0.2850371566775144 -0.15714605531126363i 
\end{pmatrix}
\\[1ex]
\psi(z_0^2) =  8.691850480681729\mathrm{e-}05
\qquad
\psi(z_0^3)  = 1.6132218289229618\mathrm{e-}04
\qquad
\psi(z_0^4) =  1.995713682778774\mathrm{e-}{04}
\\
\psi(z_0 z_1) = 0.3403108491020855
\qquad
\psi(z_0^2 z_1) =  0.4211397037776397
\qquad
\psi(z_0^3 z_1) =  0.3907598801545308
\\
\psi(z_0 z_2) = 8.64940016118678\mathrm{e-}05
\qquad
\psi(z_0^2 z_2) = 2.1686348702011776\mathrm{e-}04
\qquad
\psi(z_0^3 z_2) =  3.0310409537621507\mathrm{e-}04
\\
\psi(z_1 z_2) = 9.08880267060202\mathrm{e-}05
\qquad
\psi(z_0 z_1z_2) =  0.4301487160352333
\qquad
\psi(z_0^2z_1z_2) = 0.5320825741284974
\end{gather*}
}
This is an exact solution to (II) and an $\theta$-approximate solution
to (I) for
{\scriptsize
\[
  \theta \approx (0.8328333917364882,
            1.0953956910435199,
            1.0953959487375187,
            0.8498860518734747)
\,.
\]
}
\end{example}

Using Lemma~\ref{lem:approximate}, the $\theta$-approximate solution
in Example~\ref{ex:m2} gives the constant $\Theta 
= \frac{\theta_e \theta_f}{\theta_{ef} \theta_\varnothing}
\approx 1.6952$,
which appears in Theorem~\ref{thm:nonadjacent}.

One would hope that for larger values of $m$, we might find better
approximate solutions.  However, there are difficulties.  The
optimization problem is non-convex and high-dimensional, so it is difficult 
to find the global minimum.  Furthermore, each value of $m$ contains
within it all smaller values of $m$ as a subproblem.  This occurs in
two separate ways: first, whenever $\psi$ maps $z_i$ homomorphically to zero
for some $i$; second, whenever $B_i = B_j$ for some $i \neq j$.  In both of
these cases, the solution is equivalent to a solution for a smaller
value of $m$.  Preliminary experimentation with larger values of $m$,
($m=3,4,5,6$),
suggests that local optimization algorithms predominately end up
converging to solutions that are (at least approximately) 
equivalent to solutions from the $m=2$ case.
This could be happening for several reasons: $m$ is insufficiently 
large, local optimization is inadequate, this implementation of the
strategy is inadequate, or the strategy itself is 
inadequate.  At this time, it is unclear which of these is the main problem.

\begin{remark} \rm
\label{rmk:principalminors}
Let $X$ be an $n \times n$ hermitian matrix with non-negative
diagonal entries.  The following are equivalent:
\begin{enumerate}[(a)]
\item $X$ has a unique positive eigenvalue or $X$ is the zero matrix;
\item Every $k \times k$ principal minor of $X$
is zero or has sign $(-1)^{k-1}$, for $k = 1, \dots, n$;
\item $\det(tI-X) = t^n - a_1 t^{n-1} - a_2 t^{n-2} - \dots - a_n$,
where $a_1, \dots a_n \geq 0$.
\end{enumerate}
First note that $\mathrm{tr}(X) \geq 0$, 
so either $X$ is the zero
matrix or $X$ has at least one positive eigenvalue; 
the same is true of every principal submatrix of $X$.
But Cauchy's interlacing theorem 
(see e.g. \cite{Hwang}) implies that a principal submatrix of $X$
cannot have more positive eigenvalues than $X$ itself.  Hence if (a) is
true, then every principal submatrix of $X$ has a unique positive
eigenvalue or it is the zero matrix, i.e. (a) implies (b).
Clearly (b) implies (c), since $(-1)^{k-1}a_k$ is the sum of all
$k \times k$ principal minors.  Finally, by Descartes' rule of 
signs, (c) implies (a).  
\end{remark}

\begin{remark} \rm
\label{rmk:notmoregeneral}
It may appear at first that one could consider a more general
form for $\hat\Psi$, namely 
\begin{multline}
\label{eq:nonhomomorphically}
  \hat \Psi(a z_e z_f + b z_e + c z_f + d)
  = \psi_{ef}(a) y_e y_f + \psi_{e}(az_f+b) y_e + \psi_{f}(az_e+c) y_f 
\\
   + \psi_\varnothing(az_ez_f + bz_e + cz_f + d)
\,,
\end{multline}
where $\psi_{ef}, \psi_{e}, \psi_{f}, \psi_\varnothing$
are linear maps.  Indeed,
this is enough to guarantee the existence of $\theta$.  However, this
turns out to be no more general than assuming $\hat \Psi$ maps
$z_e, z_f$ homomorphically to $y_e, y_f$.  
There are two factors here.  First, we
are free to take $B_1 = \tfrac{1}{2} B_e$ and $B_2 = \tfrac{1}{2} B_f$.
This creates variables $z_1, z_2$ which are in a sense duplicates of
$z_e, z_f$, but not constrained in the same way.  Hence,
\eqref{eq:homomorphically} is more flexible than it at first appears.
The second, is that the condition that $\sym_{\hat \Psi}$ is Lorentzian,
imposes strong (equality) constraints on the maps
$\psi_{ef}, \psi_{e}, \psi_{f}, \psi_\varnothing$.  Hence,
\eqref{eq:nonhomomorphically} is less flexible than it at first appears.
Between these two factors, \eqref{eq:nonhomomorphically} effectively
produces same solutions as \eqref{eq:homomorphically}.
\end{remark}

\begin{remark} \rm
Another possible way to increase the search space is to increase the
size of the matrix $A$.
To do this, note that we can add any number of isolated vertices
to the graph $G$ without changing $F_0(G;\boldy)$.  We modify $S$ to
include the isolated vertices (which increases the size of $A$).
Note that we only need to consider set partitions $\pi$ of
$S$ in which the isolated vertices are singletons in $\pi$, since 
$F_\pi(\overline H; \boldy) = 0$ for all other $\pi$, so this does not 
increase the number of conditions to check in (I).
\end{remark}

\end{document}